\documentclass[]{scrartcl}

\usepackage[utf8]{luainputenc}
\usepackage[USenglish]{babel}
\usepackage{csquotes}

\usepackage[a4paper,top=27mm,bottom=20mm,inner=25mm,outer=20mm]{geometry}

\usepackage[%
  backend=bibtex,bibencoding=ascii,
  style=numeric-comp,
  giveninits=true, uniquename=init, %abbreviate first names
  natbib=true,
  url=true,
  doi=true,
  isbn=false,
  backref=false,
  maxnames=99,
  ]{biblatex}
\AtBeginBibliography{\sloppy}

\usepackage{amsmath}
\allowdisplaybreaks
\numberwithin{equation}{section}
\usepackage{amssymb}
\usepackage{commath}
\usepackage{mathtools}
\usepackage{bbm}
\usepackage{nicefrac}
\usepackage{subdepth}

\usepackage{siunitx}
\usepackage[plainpages=false,pdfpagelabels,hidelinks,unicode]{hyperref}

\usepackage{amsthm}
\usepackage{thmtools}
\usepackage{etoolbox}
\makeatletter
\patchcmd{\thmt@setheadstyle}
 {\bgroup\thmt@space}
 {\thmt@space}
 {}{}
\patchcmd{\thmt@setheadstyle}
 {\egroup\fi}
 {\fi}
 {}{}
\makeatother
\declaretheoremstyle[
  bodyfont=\normalfont\itshape,
  headformat=\NAME\ \NUMBER\NOTE,
]{myplain}
\declaretheoremstyle[
  headformat=\NAME\ \NUMBER\NOTE,
]{mydefinition}
\newcommand{\envqed}{{\lower-0.3ex\hbox{$\triangleleft$}}}
\declaretheorem[style=myplain,numberwithin=section]{theorem}

\declaretheorem[style=myplain,numberwithin=section]{proposition}

\makeatletter
\@for\envname:=lemma,proposition,conjecture,corollary,definition,remark,example,assumption\do{%
  \global\expandafter\let\csname c@\envname\endcsname\c@theorem}
\makeatother
\makeatletter
\@for\envname:=theorem,lemma,proposition,conjecture,corollary,definition,remark,example,assumption\do{%
  \expandafter\def\csname theH\envname\endcsname{\thesection.\arabic{theorem}}}
\makeatother

\usepackage{color}
\usepackage{graphicx}
\usepackage[small]{caption}
\usepackage{subcaption}

\begingroup\expandafter\expandafter\expandafter\endgroup
\expandafter\ifx\csname pdfsuppresswarningpagegroup\endcsname\relax
\else
\fi

\usepackage{booktabs}

\usepackage{enumitem}

\usepackage{ifluatex}
\ifluatex
  \usepackage[no-math]{fontspec}
\else
  \usepackage[T1]{fontenc}
\fi
\usepackage{newpxtext,newpxmath}

\let\epsilon\varepsilon
\let\phi\varphi
\let\straightrho\rho % spectral radius, distinct from the density \varrho
\let\rho\varrho

\renewcommand{\O}{\mathcal{O}} % Landau symbol
\providecommand\R{}% does nothing, if already defined
\renewcommand{\R}{\mathbb{R}}

\renewcommand{\vec}[1]{\pmb{#1}} % grid functions (nodal values) are bold

\newcommand{\Jac}{J} % Jacobian determinant of the element mapping
\newcommand{\Ja}[1]{\Jac a^{#1}} % contravariant vector of direction #1 (not normalized)
\newcommand{\ndir}{n} % generic direction vector of a flux or splitting (not normalized)
\newcommand{\nfrz}[1]{\overline{\Ja{#1}}} % M-weighted mean of Ja^d along one grid line, the frozen vector of the line-frozen variant (written directly instead of a new letter)
\newcommand{\sigmaE}{\sigma} % used as \sigmaE_d: maximum of |Ja^d_i| over the nodes of one element (element-scaled variant)
\newcommand{\Hel}{H} % element size
\newcommand{\dxi}{\Delta\xi} % interior node spacing in reference coordinates
\newcommand{\Nn}{N} % number of nodes per direction and element
\newcommand{\Ngeo}{p_{\mathrm{geo}}} % polynomial degree of the element mapping in each reference coordinate (as in Ranocha et al. 2025, Theorem 3.10)

\newcommand{\Dp}{D^{+}} % upwind SBP operator
\newcommand{\Dm}{D^{-}} % upwind SBP operator
\newcommand{\Dpm}{D^{\pm}} % upwind SBP operator
\newcommand{\Dc}{D} % central operator (D^+ + D^-)/2
\newcommand{\Kd}{K} % dissipation operator (D^- - D^+)/2
\newcommand{\Mn}{M} % diagonal norm (mass) matrix
\newcommand{\qord}{p} % interior order of D^+ and D^- (p as in Mattsson 2017 and Ranocha et al. 2025)
\newcommand{\rbd}{r} % degree of exactness of D^+ and D^- in every row, r = floor(p/2) (boundary order r as in Mattsson 2017)

\newcommand{\sos}{c} % speed of sound (the letter a is part of the contravariant vectors Ja^d)

\newcommand{\fp}{f^{+}} % positive part of a flux vector splitting
\newcommand{\fm}{f^{-}} % negative part of a flux vector splitting
\newcommand{\fpm}{f^{\pm}} % both parts of a flux vector splitting
\newcommand{\gd}{g} % dissipative part f^+ - f^- of a splitting as implemented (not positively homogeneous of degree one in n)
\newcommand{\gh}{\widehat{g}} % positively homogeneous extension |n| g(u; n/|n|); the extensions of f^+ and f^- are named only in words
\newcommand{\gam}{\gamma} % nodal values entering the dissipation, D f + K gamma
\newcommand{\uref}{\overline{u}} % reference state of the mean-corrected variant
\newcommand{\cstate}{u_\infty} % constant (free-stream) state, as in Ranocha et al. 2025

\newcommand{\dt}{\Delta t} % time step size
\newcommand{\specrad}{\straightrho} % spectral radius of the matrix of the linear semidiscretization (superscripts orig, corr)

\newcommand{\vorig}{original} % scheme of the earlier article
\newcommand{\vel}{element-scaled} % Trixi.jl v0.18.13
\newcommand{\vlf}{line-frozen} % one frozen contravariant vector per grid line
\newcommand{\vmc}{mean-corrected} % reference state: element mean weighted in reference space

\newcommand{\orcid}[1]{ORCID:~\href{https://orcid.org/#1}{#1}}
\usepackage{authblk}

\newenvironment{keywords}{\par\textbf{Key words.}}{\par}
\newenvironment{AMS}{\par\textbf{AMS subject classification.}}{\par}

\title{Scaling and free-stream preservation of upwind summation-by-parts methods on curved meshes}

\author[1]{Joshua~Lampert\thanks{\orcid{0009-0007-0971-6709}}}
\affil[1]{Department of Mathematics, University of Hamburg, Germany}

\author[2]{Andrew~R.~Winters\thanks{\orcid{0000-0002-5902-1522}}}
\affil[2]{Department of Mathematics; Applied Mathematics, Linköping University, Sweden}

\author[3]{Hendrik~Ranocha\thanks{\orcid{0000-0002-3456-2277}}}
\affil[3]{Institute of Mathematics, Johannes Gutenberg University Mainz, Germany}

\date{December 23, 2026}

\makeatletter
\hypersetup{pdfauthor={Joshua Lampert, Andrew R. Winters, Hendrik Ranocha}}
\hypersetup{pdftitle={Scaling and free-stream preservation of upwind summation-by-parts methods on curved meshes}}
\makeatother

\begin{document}

\maketitle

\begin{abstract}
\noindent
  Upwind summation-by-parts operators combined with flux vector splitting yield high-order finite difference methods with built-in dissipation.
On curved meshes, the formulation of Ranocha et al.\ [J.\ Comput.\ Phys.\ 520 (2025) 113471, \url{https://doi.org/10.1016/j.jcp.2024.113471}] evaluates the flux vector splitting with the contravariant vectors of the mapping, whose length is proportional to the element size.
We show that this scales the dissipation incorrectly.
As a consequence, the scheme depends on the unit of length, loses one order of the truncation error under element refinement in two space dimensions, requires time steps proportional to the square of the grid spacing, and does not reduce to the Cartesian scheme.
Moreover, it preserves free streams only under conditions on the splitting, the operator, and the mesh, and we correct the corresponding theorem.
We compare correctly scaled alternatives that only use the upwind operators, including two variants that preserve free streams for every splitting and every mesh.
Numerical experiments for the compressible Euler equations illustrate the accuracy, time step restrictions, robustness, and cost of the variants.

\end{abstract}



\section{Introduction}
\label{sec:introduction}

Numerical methods for conservation laws on curved meshes should preserve constant states.
Central schemes are free-stream preserving (FSP), e.g., if the metric terms are computed in conservative (curl) form with the same derivative operator that is applied to the fluxes \cite{visbal2002use,kopriva2006metric}.
For finite-difference WENO schemes, whose dissipation acts on fluxes that depend on the metric terms, FSP has been obtained, e.g., by freezing the metric terms in the dissipation \cite{nonomura2015new} or by subtracting the dissipation of a reference state \cite{su2023reformulated}.

Upwind summation-by-parts (SBP) operators \cite{mattsson2017diagonal,mattsson2027boundary} with flux vector splitting yield high-order methods with built-in dissipation.
Their extension to curved meshes evaluates the splitting with the contravariant vectors of the mapping \cite{ranocha2025robustness}, with a proposed sufficient condition for FSP \cite[Theorem~3.10]{ranocha2025robustness} that restricts the degree of the mapping.
We show that this formulation does not scale the dissipation with the length of the contravariant vectors correctly, so that the scheme depends on the unit of length, does not reduce to the Cartesian scheme, and its dissipation can lose one order of accuracy under element refinement; for linear advection, it needs time steps $\dt = \O(h^2)$ (Section~\ref{sec:original}).
We correct its FSP theorem and compare three correctly scaled alternatives that only use the upwind operators (Sections~\ref{sec:alternatives} and~\ref{sec:numerical_experiments}).

\section{Upwind SBP methods on curved meshes}
\label{sec:setting}

Consider $\partial_t u + \nabla \cdot f(u) = 0$ in 2D with the flux $f(u; \ndir) = \ndir_1 f_1(u) + \ndir_2 f_2(u)$ in direction $\ndir \in \R^2$.
On an element mapped from $(\xi_1, \xi_2) = (\xi, \eta) \in [-1,1]^2$ with Jacobian $\Jac > 0$ and contravariant vectors $\Ja{1} = (y_\eta, -x_\eta)$, $\Ja{2} = (-y_\xi, x_\xi)$, it reads $\Jac \partial_t u + \sum_{d} \partial_{\xi_d} f(u; \Ja{d}) = 0$.
A flux vector splitting $f = \fp + \fm$ has the dissipative part $\gd = \fp - \fm$.
We use the Lax--Friedrichs (LF), van Leer--Hänel (VH) \cite{vanleer1982flux,hanel1987accuracy}, and Drikakis--Tsangaris (DT) \cite{drikakis1993solution} splittings of the compressible Euler equations in the form of \cite[Section~3.4]{ranocha2025robustness}.
They accept any $\ndir \in \R^2$ but are not positively homogeneous of degree one in $\ndir$, e.g., LF has $\gd(u; \ndir) = (\lvert v \rvert + \sos) u$ with the velocity $v$ and the speed of sound $\sos$.
The homogeneous extension of $\gd$ is $\gh(u; \ndir) = \lvert \ndir \rvert \gd(u; \ndir / \lvert \ndir \rvert)$ for $\ndir \ne 0$ and $\gh(u; 0) = 0$, and analogously for $\fpm$.

The upwind SBP operators $\Dpm$ of \cite{mattsson2017diagonal,mattsson2027boundary} with interior order $\qord$ on $\Nn$ nodes in $[-1,1]$ are exact for polynomials of degree $\le \rbd = \lfloor \qord/2 \rfloor$.
With $\Dc = (\Dp + \Dm)/2$ and $\Kd = (\Dm - \Dp)/2$, the matrix $\Mn \Kd$ is symmetric and positive semidefinite for the diagonal norm $\Mn$ \cite[eq.~(3)]{mattsson2017diagonal}, and $\Dm \vec{f}^+ + \Dp \vec{f}^- = \Dc (\vec{f}^+ + \vec{f}^-) + \Kd (\vec{f}^+ - \vec{f}^-)$.
All schemes apply $\Dm$ to $\vec{f}^+$ and $\Dp$ to $\vec{f}^-$ along the grid lines of direction $d$, where $\vec{f}^+ + \vec{f}^- = f(\vec{u}; \Ja{d})$.
Thus, they share the central part $\Dc_d f(\vec{u}; \Ja{d})$, and their volume terms differ only in the nodal values $\gam^d_i$ of the dissipation $\Kd_d \vec{\gam}^d$.
We compare four different versions:
\begin{equation}
\label{eq:variants}
\begin{aligned}
  &\text{\vorig{} \cite{ranocha2025robustness}:} && \gam^d_i = \gd(u_i; \Ja{d}_i),
  &\qquad &\text{\vel{}:} && \gam^d_i = \sigmaE_d \, \gd(u_i; \Ja{d}_i / \sigmaE_d),
  \\
  &\text{\vlf{}:} && \gam^d_i = \gh(u_i; \nfrz{d}),
  &\qquad &\text{\vmc{}:} && \gam^d_i = \gh(u_i; \Ja{d}_i) - \gh(\uref; \Ja{d}_i),
\end{aligned}
\end{equation}
where $\sigmaE_d$ is the maximum of $\lvert \Ja{d}_i \rvert$ over the nodes of the element, $\nfrz{d}$ the mean of $\Ja{d}$ along the grid line weighted by $\Mn$, and $\uref$ the mean of $u$ over the element weighted by $\Mn \otimes \Mn$.
With $\vec{f}^\pm = \tfrac12 (f(\vec{u}; \Ja{d}) \pm \vec{\gam}^d)$, all schemes need only the upwind operators; e.g., the \vlf{} scheme adds $\tfrac12 f(u_i; \Ja{d}_i - \nfrz{d})$ to the homogeneous extensions of $\fpm(u_i; \nfrz{d})$.
The metric terms are computed with $\Dc$.
The interface terms use the numerical flux $\fp(u_l; \ndir) + \fm(u_r; \ndir)$ of the splitting (\vorig{}) or of its homogeneous extension (others).
Since $\Dc_{1,2}$ commute, the discrete metric identities hold in 2D \cite{kopriva2006metric}, and all schemes yield $\Jac \partial_t \vec{u} = - \sum_d \Kd_d \vec{\gam}^d(\cstate)$ for a constant state $\cstate$ on periodic meshes.
Hence, a scheme preserves the free stream $\cstate$ if $\Kd \vec{\gam}^d(\cstate) = \vec{0}$ on all grid lines.
All schemes are conservative, since $\vec{1}^T \Mn \Kd = (\Mn \Kd \vec{1})^T = \vec{0}^T$.

\section{The original scheme}
\label{sec:original}

The \vorig{} scheme \cite{ranocha2025robustness} inserts $\Ja{d}$, which scales like the element size $\Hel$, directly into the splitting.
For LF, $\gd(u_i; \Ja{d}_i) = \gh(u_i; \Ja{d}_i) / \lvert \Ja{d}_i \rvert$, so on square Cartesian elements, it is the LF scheme with wave speed times $2/\Hel$.

\begin{theorem}
  If the mesh is scaled by $s > 0$ and the solution values are kept, then $\partial_t \vec{u} \mapsto \partial_t \vec{u} / s$ for the \vel{}, \vlf{}, and \vmc{} schemes and every splitting, but not for the \vorig{} scheme with LF, VH, or DT.
\end{theorem}
\begin{proof}
  The scaling $x \mapsto s x$ gives $\Jac \mapsto s^2 \Jac$ (in 2D), $\Ja{d} \mapsto s \Ja{d}$, $\sigmaE_d \mapsto s \sigmaE_d$, and $\nfrz{d} \mapsto s \nfrz{d}$, while $\uref$ does not change.
  Since $\gh(u; s \ndir) = s \gh(u; \ndir)$ for all $\ndir$, the central part, the $\gam^d_i$ of the correctly scaled schemes, and their interface fluxes scale with $s$.
  For the \vorig{} scheme on square Cartesian elements with $v = 0$, pressure proportional to $\varrho$, $\varrho$ depending only on $x_1$, and matching traces, the central mass flux vanishes and the mass component of $\gam^d$ ($\varrho \sos$ for LF and DT, $\varrho \sos / 2$ for VH) does not depend on $\Ja{d}$, so the mass residual scales with $1 / s^2$ if $\Kd_1 \vec{\varrho} \ne \vec{0}$.
\end{proof}

Next, we refine the elements with $\Nn$ fixed, so that $h = \Hel \dxi / 2$ with the interior node spacing $\dxi$ on $[-1, 1]$.

\begin{theorem}
  (a) Let the elements be the images of the squares of side $\Hel$ of a uniform grid under a fixed smooth mapping with nonsingular Jacobian, $\Hel$ sufficiently small, $u$ smooth, and $\gd$ smooth on a neighborhood of $\{ (u(x), \ndir) : \lvert \ndir \rvert \le 1 \}$ (for LF, this excludes stagnation points; for DT, it requires $\lvert v \rvert < \sos$).
  Then the dissipation part $\Jac^{-1} \Kd_d \vec{\gam}^d$ of the truncation error is $\O(h^{2 \rbd + 1})$ at interior and $\O(h^{\rbd})$ at boundary nodes for the correctly scaled schemes, but only $\O(h^{2 \rbd})$ and $\O(h^{\rbd - 1})$ for the \vorig{} scheme.
  % The constants depend on the mapping, $u$, $\gd$, the operator, and $\Nn$, but not on $\Hel$.
  (b) For linear advection with velocity $\beta$ on a periodic mesh and LF with speed $\lambda \ge \lvert \beta \rvert$, $\lambda > 0$, the spectral radii of the semidiscretizations satisfy $\specrad^{\mathrm{orig}} \ge C_1 \lambda / (\Hel h)$ and $\specrad^{\mathrm{corr}} \le (C_2 \lvert \beta \rvert_1 + C_3 \lambda) / h$ with $C_i > 0$ depending only on the 1D operators and $\Nn$.
  Hence, a fixed explicit Runge--Kutta method needs $\dt = \O(\Hel h) = \O(h^2)$ for the \vorig{} scheme with fixed $\Nn$.
\end{theorem}
\begin{proof}[Proof sketch]
  (a) Since row $i$ of $\Kd$ annihilates polynomials of degree $\le k$ ($k = 2 \rbd + 1$ at interior and $k = \rbd$ at boundary nodes), $(\Kd \vec{\phi})_i = \O(\dxi^k \max \lvert \partial_{\xi_d}^{k+1} \phi \rvert)$.
  Along a grid line, $\Jac \sim \Hel^2$, $\lvert \Ja{d} \rvert \sim \Hel$, $\partial_{\xi_d}^j u = \O(\Hel^j)$, and $\partial_{\xi_d}^j \Ja{d} = \O(\Hel^{j+1})$ (apply the transverse rows of $\Dc$ to coordinate differences, using $\Dc \vec{1} = \vec{0}$), so the chain rule gives $\partial_{\xi_d}^j \gam^d = \O(\Hel^{j+1})$ for the correctly scaled schemes, hence $\Jac^{-1} \Kd \vec{\gam}^d = \O(h^k)$.
  For the \vorig{} scheme, it gives only $\partial_{\xi_d}^j \gam^d = \O(\Hel^j)$, hence $\O(\Hel^{-2} \dxi^k \Hel^{k+1}) = \O(h^{k-1})$; e.g., LF with constant speed $\lambda$ and $u = x_1^{k+1}$ on squares gives $\lambda (\Hel/2)^{k-1} (\Kd \vec{\xi}^{k+1})_i$.
  (b) The boundary entries of $\Dc$ cancel with the convective part of the interface terms ($\Mn \Dc + \Dc^T \Mn = B$), so the diagonal entries of the system matrix consist of $-4 \lambda \Kd_{ii} / \Hel^2 \le 0$ (\vorig{}) or $-2 \lambda \Kd_{ii} / \Hel \le 0$ (others) per direction and, at the boundary nodes, $-2 \lambda / (\Hel^2 \Mn_{ii}) < 0$ or $-\lambda / (\Hel \Mn_{ii}) < 0$.
  The absolute value of their mean bounds $\specrad$ from below, and the $\infty$-norm bounds it from above.
\end{proof}

At boundary nodes, the central part has truncation order $\rbd$, and the dissipation of the \vorig{} scheme can reduce it to $\rbd - 1$.
With the usual gain of one order \cite{svard2006order}, we expect convergence orders of about $\rbd$ instead of $\rbd + 1$.

\begin{theorem}
\label{thm:fsp_scaled}
  Consider the \vorig{} or \vel{} scheme and a constant state $\cstate$.
  On every grid line of direction $d$, let the values $\Ja{d}_i$ lie on a polynomial of degree $\le \nu_d$ in $\xi_d$, and let the values \eqref{eq:variants} for $\vec{u} \equiv \cstate$ satisfy $\gam^d_i = P(\Ja{d}_i)$ for a polynomial $P$ on $\R^2$ of degree $\le m$ (per grid line).
  If $m \nu_d \le \rbd$ for $d \in \{1, 2\}$, then the scheme is FSP.
\end{theorem}
\begin{proof}
  On each grid line, the values $\gam^d_i = P(\Ja{d}_i)$ lie on a polynomial of degree $\le m \nu_d \le \rbd$ in $\xi_d$, so $\Kd \vec{\gam}^d = \vec{0}$.
\end{proof}

If the mapping has degree $\le \Ngeo$ in each of $\xi$ and $\eta$, then $\nu_d \le \Ngeo$, since $\Dc$ acts across the grid lines of direction $d$.
% Theorem~\ref{thm:fsp_scaled} replaces \cite[Theorem~3.10]{ranocha2025robustness}.
For LF, $\vec{\gam}^d$ is constant for $\vec{u} \equiv \cstate$, so the original and element-scaled schemes are FSP.
For VH, $m = 2$, so the theorem covers bilinear meshes for $\qord \ge 4$ and quadratic ones for $\qord \ge 8$.
For DT, $P$ has degree at most $2$ on grid lines with $\lvert v \cdot \ndir_i \rvert \le \sos$ at all nodes and at most $1$ on grid lines with $v \cdot \ndir_i \ge \sos$ or $v \cdot \ndir_i \le -\sos$ at all nodes, with $\ndir_i = \Ja{d}_i$ (\vorig{}) or $\Ja{d}_i / \sigmaE_d$ (\vel{}).
On fixed-shape elements, $\Ja{d}/\sigmaE_d$ does not depend on $\Hel$, $\vec{\gam}^d$ is proportional to $\Hel$, and $\Jac$ to $\Hel^2$.
Hence, the free-stream residual of the \vel{} scheme is zero or proportional to $1/\Hel$.

\section{Correctly scaled alternatives}
\label{sec:alternatives}

The \vlf{} and \vmc{} schemes are related to \cite{nonomura2015new} and \cite[eqs.~(34)--(44)]{su2023reformulated}, respectively.

\begin{proposition}
\label{prop:alternatives}
  The \vlf{} and \vmc{} schemes are FSP for all splittings, operators, and meshes.
  The \vel{}, \vlf{}, and \vmc{} schemes coincide with $\Dc_d f(\vec{u}; \Ja{d}) + \Kd_d \gh(\vec{u}; \Ja{d})$ on elements with constant $\Ja{d}$.
  In particular, they reduce to the Cartesian scheme on Cartesian meshes.
\end{proposition}
\begin{proof}
  For $\vec{u} \equiv \cstate$, $\vec{\gam}^d$ is constant along each grid line (\vlf{}) or zero (\vmc{}, since $\uref = \cstate$), and $\Kd \vec{1} = \vec{0}$.
  Constant $\Ja{d}$ gives $\sigmaE_d = \lvert \Ja{d} \rvert$, $\nfrz{d} = \Ja{d}$, and a constant $\gh(\uref; \Ja{d})$ on the element.
\end{proof}

\section{Numerical experiments}
\label{sec:numerical_experiments}

We use Julia \cite{bezanson2017julia}, Trixi.jl \cite{ranocha2022adaptive,schlottkelakemper2021purely}, upwind operators of order $\qord = 4$ of \cite{mattsson2017diagonal} (M2017) and \cite{mattsson2027boundary} (MNW2027) from SummationByPartsOperators.jl \cite{ranocha2021sbp}, OrdinaryDiffEq.jl \cite{rackauckas2017differentialequations}, and Makie.jl \cite{danisch2021makie}.
We solve the ideal compressible Euler equations on periodic meshes of $[0, 2]^2$ from the families S (smooth), W (warped), F (fixed curved element shape), and Fb (fixed bilinear shape) available in our reproducibility repository \cite{lampert2026scalingRepro}.
For a free stream with Mach number $0.5$ (M2017, $\Nn = 13$), the \vlf{} and \vmc{} schemes, all schemes with LF, and all schemes on the bilinear family Fb preserve it up to round-off (maximum of $\lvert \partial_t \vec{u} \rvert$ at most \num{2.9e-10} on S, F, Fb), as predicted in Sections~\ref{sec:original} and~\ref{sec:alternatives}.
With VH and $2 \times 2$ to $16 \times 16$ elements, the residual of the \vel{} scheme decreases from \num{1.6e-3} to \num{1.4e-4} on S but increases from \num{3.5e-3} to \num{2.8e-2} on F, whose elements are not bilinear.

\begin{figure}
\centering
  \includegraphics[width=\linewidth]{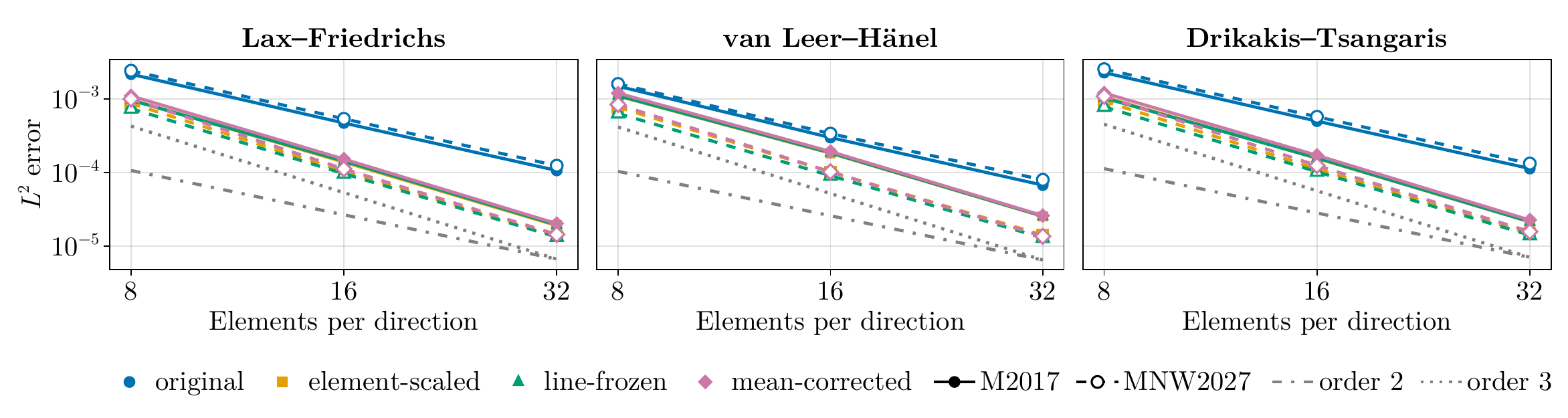}
\caption{Discrete $L^2$ error of all conserved variables at $t = 0.5$ for the manufactured solution on the warped family W with $\Nn = 13$, for the operators of \cite{mattsson2017diagonal} (M2017) and \cite{mattsson2027boundary} (MNW2027) and three splittings.}
\label{fig:convergence}
\end{figure}

Figure~\ref{fig:convergence} shows the errors for a smooth manufactured solution, integrated with the fourth-order method of \cite{ranocha2021optimized} and tolerances $10^{-10}$.
The \vorig{} scheme converges with order about $2$ and the correctly scaled schemes with $3$, as expected from Section~\ref{sec:original}, since the solution has Mach numbers at most $0.52$ and no stagnation points.
On the $32 \times 32$ mesh, for each operator and splitting, the errors of the correctly scaled schemes differ by at most $\SI{12}{\percent}$, whereas that of the \vorig{} scheme is $2.7$ to $9.4$ times larger than the smallest of them.
In an isentropic solid-body rotation with Mach numbers from $0.71$ to $1.24$ on annulus meshes \cite{lampert2026scalingRepro}, where frozen vectors and local metric terms differ by up to $90^\circ$, the $L^2$ error of the \vlf{} scheme after one revolution is at most that of the \vel{} scheme with LF, but up to $2$ (VH) and $21$ (DT) times larger otherwise.

\begin{table}
\centering
\caption{Kelvin--Helmholtz instability on the warped mesh (last row: Cartesian mesh; $8 \times 8$ elements, $\qord = 4$, $\Nn = 17$): right-hand side (RHS) evaluations with error-based step size control or, in parentheses, time of failure (final time $10$).
Time/RHS: median time per evaluation relative to \vel{} (one thread, Apple M4 Max, mean of two runs); sweep: completed runs for $\Nn \in \{9, 13, 17, 25\}$, both operators, all splittings; tuned CFL: estimated total cost relative to \vel{} with CFL-based step size control at the largest successful tested CFL number (bisection to $\SI{4}{\percent}$), over the cases in which both schemes have one (their number if fewer than six; Cartesian: cases with one).}
\label{tab:khi}
\footnotesize
\setlength{\tabcolsep}{4pt}
\begin{tabular*}{\linewidth}{@{\extracolsep{\fill}}lccccccccc@{}}
  \toprule
  & \multicolumn{3}{c}{M2017} & \multicolumn{3}{c}{MNW2027} & & & \\
  \cmidrule(lr){2-4} \cmidrule(lr){5-7}
  & LF & VH & DT & LF & VH & DT & time/RHS & sweep & tuned CFL \\
  \midrule
  \vorig{} & (4.60) & (3.08) & (0.06) & 276750 & (3.19) & (0.02) & 0.80--0.87 & 7/24 & 0.41 (1/6) \\
  \vel{} & 470502 & 265802 & 536242 & 546754 & 317262 & 608418 & 1 & 24/24 & 1 \\
  \vlf{} & 203754 & 149910 & 207918 & 297810 & 244418 & 322038 & 1.14--1.17 & 21/24 & 0.46--0.91 \\
  \vmc{} & 212490 & (5.21) & 219722 & 296282 & 274786 & 323186 & 1.39--1.48 & 22/24 & 0.59--1.34 (5/6) \\
  Cartesian & (4.56) & (4.50) & 10018 & 13866 & 9354 & 14118 & -- & 20/24 & 4/6 \\
  \bottomrule
\end{tabular*}
\end{table}

Finally, we test robustness with the Kelvin--Helmholtz instability of \cite[Section~5.7]{ranocha2025robustness} up to $t = 10$, with coordinates and times scaled by $10$ to fit the warped mesh of \cite[Section~5.6]{ranocha2025robustness} on $[-10, 10]^2$, using the strong stability preserving method of \cite{kraaijevanger1991contractivity,fekete2022embedded}, tolerances $10^{-6}$, and the error-based step size controller of \cite{ranocha2021optimized}.
The \vorig{} scheme fails in five of six cases (Table~\ref{tab:khi}), whereas the correctly scaled schemes complete at least as many runs as the Cartesian scheme.
% The failures we inspected are losses of positivity.
The \vel{} scheme completes all runs but needs $1.2$ to $2.6$ times the evaluations of the other two, consistent with its larger initial spectral radius (LF, DT) on the thin elements of this mesh.
On the meshes S and W with $16 \times 16$ elements and $\Nn = 9$, which have no thin elements, the \vel{} and \vlf{} schemes complete the same five of twelve runs, with numbers of evaluations agreeing within $\SI{3}{\percent}$.
Our extension of the element-local LF splitting of \cite{stewart2026dual} to curved meshes, $\gam^d_i = \sigmaE_d \lambda_E u_i$ with $\lambda_E = \max_j (\lvert v_j \rvert + \sos_j)$ over the element, is FSP but failed in $7$ of the $12$ LF runs of the sweep and on these meshes (\vel{}: $2$).
The estimated total cost (time per evaluation times evaluations) of the \vlf{} and \vmc{} runs is $0.45$ to $0.90$ and $0.58$ to $0.76$ times that of the \vel{} scheme, respectively, except for the \vmc{} scheme with MNW2027 and VH ($1.29$).
With CFL-based step size control at the largest successful CFL number (Table~\ref{tab:khi}), the runs need $1.18$ to $1.65$ times the evaluations of the runs with error-based control; the \vmc{} scheme with M2017 and VH fails for all tested CFL numbers down to $0.28$.

\section{Summary and conclusions}
\label{sec:summary}

We have shown that the curved upwind SBP scheme of \cite{ranocha2025robustness} scales its dissipation incorrectly.
With LF, all three correctly scaled alternatives are FSP on every mesh and reduce to the Cartesian scheme, and the \vel{} and \vlf{} schemes differ only in the factor $\sigmaE_d$ of the dissipation.
The \vel{} scheme is more dissipative: it completed all Kelvin--Helmholtz runs but needs more evaluations on thin elements, whereas two of the three failures of the \vlf{} scheme (and two of the four of the Cartesian scheme) are with LF.
With VH and DT, the \vel{} scheme is FSP only under the conditions of Section~\ref{sec:original}, and the \vlf{} scheme had larger errors in the annulus test.
We recommend the \vlf{} scheme with LF: it was the most accurate with LF in the annulus test, and its total cost on the warped mesh is $0.50$ to $0.63$ times that of the \vel{} scheme.
The volume dissipation of \cite{bercik2026stable} preserves conservation, free streams, and energy or entropy stability of the underlying scheme, but it requires operators other than $\Dpm$.

\section*{Acknowledgments}

HR was supported by the Deutsche Forschungsgemeinschaft (DFG, German Research Foundation, project number 528753982 as well as within the DFG priority program SPP~2410 with project number 526031774).

\section*{Declaration of generative AI and AI-assisted technologies in the manuscript preparation process}

Claude Opus~5.5 and Codex GPT-6.3-Astra were used to assist in the preparation of this work.
All authors reviewed and edited the content as needed and take full responsibility.

\section*{Data availability}

All source code and data required to reproduce the numerical experiments are available in our reproducibility repository \cite{lampert2026scalingRepro}, which also contains further dissipation variants and numerical experiments.

\printbibliography

\end{document}